\documentclass[11pt]{amsart}
\usepackage[utf8]{inputenc}
\usepackage[T1]{fontenc}
\usepackage{lmodern}
\usepackage{amsmath,amssymb,amsthm,mathtools}
\usepackage{graphicx}
\usepackage{booktabs}
\usepackage{enumitem}
\usepackage[margin=2.7cm]{geometry}
\usepackage[colorlinks=true,linkcolor=blue,citecolor=blue,urlcolor=blue]{hyperref}

\newtheorem{theorem}{Theorem}[section]
\newtheorem{proposition}[theorem]{Proposition}
\newtheorem{lemma}[theorem]{Lemma}
\newtheorem{corollary}[theorem]{Corollary}
\newtheorem{hypothesis}[theorem]{Hypothesis}
\theoremstyle{remark}
\newtheorem{remark}[theorem]{Remark}

\newcommand{\R}{\mathbb{R}}
\newcommand{\Q}{\mathbb{Q}}
\newcommand{\Qbar}{\overline{\mathbb{Q}}}
\newcommand{\Sph}{\mathbb{S}^{N-1}}
\newcommand{\dd}{\,\mathrm{d}}
\DeclareMathOperator{\dv}{div}

\title[A shape functional for Schiffer's conjecture]{A shape functional for the Schiffer--Pompeiu conjectures: shape derivatives, Hessian and local rigidity of balls}

\author{Diaraf Seck}
\address{Laboratoire de Math\'ematiques de la D\'ecision et d'Analyse Num\'erique (LMDAN), Doctoral School of Mathematics and Computer Science, Universit\'e Cheikh Anta Diop, Dakar, Senegal}
\email{diaraf.seck@ucad.edu.sn}

\date{November 30, 2026}

\begin{document}


\begin{abstract}
We revisit the shape-optimization approach to the Schiffer and Pompeiu conjectures proposed in earlier work of the author, replacing the functional used there by $F(\Omega)=\int_{\partial\Omega}(u-\bar u)^2\dd\sigma$, where $u$ is a Neumann eigenfunction and $\bar u$ its mean over the boundary. The zeros of $F$ are exactly the Schiffer domains, which are therefore global minimizers and critical points. We derive the Hadamard formula for $dF$ by means of an adjoint state, and compute the Hessian at any Schiffer domain and, explicitly, on the ball. Using a generalized form of Bourget's hypothesis (a consequence of the theorems of Siegel and Lindemann), we prove that the radial eigenvalues of the ball are simple and that the Hessian is positive on every mode orthogonal to translations and dilations, in every dimension; this positivity holds in an $H^{-1}$ norm only. We then give a new proof of the local rigidity of balls, a result due to Agranovsky in the plane and to Kobayashi in every dimension: an implicit-function-type argument with loss of one derivative, closed by interpolation. Finally we discuss an index constraint and a numerical strategy, which we implement: the numerical tests confirm the formulas above, illustrate the rigidity of discs, and a $D_{10}$-symmetric search recovers, as a numerical zero of $F$, a domain whose normalized wave number lies in the interval certified by Colbrook and Stepaniants for their counterexample.
\end{abstract}

\maketitle

\section{Introduction}

Let $\Omega\subset\R^N$ be a smooth bounded domain. Schiffer's conjecture asserts that if the overdetermined problem
\begin{equation}\label{eq:schiffer}
\Delta u+\lambda u=0\ \text{in }\Omega,\qquad \partial_\nu u=0\ \text{on }\partial\Omega,\qquad u=c\ne0\ \text{on }\partial\Omega,
\end{equation}
has a solution with $\lambda>0$, then $\Omega$ is a ball; it is Problem~80 in Yau's list \cite{Yau}. For bounded simply connected Lipschitz domains it is equivalent to the Pompeiu conjecture \cite{BST,Williams76}, and the boundary of a Lipschitz domain without the Pompeiu property is analytic \cite{Williams81}. In \cite{Seck24}, these questions are approached through shape optimization, in particular via the functional $J_2(\Omega)=\int_{\partial\Omega}u^2\dd\sigma+\gamma|\Omega|$ and an infinite-dimensional Riemannian shape Hessian.

We propose to replace $J_2$ by
\begin{equation}\label{eq:F}
F(\Omega)=\int_\Gamma(u-\bar u)^2\dd\sigma,\qquad \bar u=\frac1{|\Gamma|}\int_\Gamma u\dd\sigma,\qquad \Gamma=\partial\Omega,
\end{equation}
where $\lambda=\lambda_j(\Omega)$ is a simple Neumann eigenvalue and $u$ the associated eigenfunction, normalized by $\int_\Omega u^2=1$. Then $F\ge0$, and $F(\Omega)=0$ if and only if $\Omega$ satisfies \eqref{eq:schiffer}. Schiffer domains are thus global minimizers of $F$, automatically critical, which is not the case for $J_2$.

\subsection*{Known results} Berenstein \cite{Berenstein80} and Berenstein and Yang \cite{BerensteinYang87} proved that infinitely many admissible eigenvalues force the ball. In the plane, the conjecture holds when $\lambda$ is small in the Neumann spectrum \cite{Aviles,Deng} and when $u$ has no saddle point \cite{WillmsGladwell}. Near the ball, rigidity was proved by Agranovsky \cite{Agranovsky} in the plane and by Kobayashi \cite{Kobayashi} in every dimension; see also Canuto \cite{Canuto} for stability results obtained by a perturbation method.

\subsection*{Context: the 2026 counterexamples} Colbrook and Stepaniants \cite{ColbrookStepaniants} constructed, by a computer-assisted proof, a non-circular planar domain with analytic boundary satisfying \eqref{eq:schiffer}, disproving the planar Schiffer and Pompeiu conjectures. Cao-Labora and de Dios Pont \cite{CaoLaboraDeDiosPont} independently obtained counterexamples. Guo \cite{Guo} constructed convex counterexamples in several dimensions. Consequently, $F$ has zeros that are not balls, and no statement of the form ``every minimizer of $F$ is a ball'' holds without further assumptions. The relevant framework becomes: local rigidity, index constraints, numerical search.

\subsection*{Main results}
\begin{itemize}[leftmargin=*]
\item Hadamard formula for $dF$ with an adjoint state (Proposition~\ref{prop:dF}).
\item Hessian at a Schiffer domain (Proposition~\ref{prop:hessian}) and on the ball (Proposition~\ref{prop:hessball}).
\item Bourget's hypothesis generalized to rational orders, and simplicity of the radial eigenvalues of the ball (Corollaries~\ref{cor:bourget} and~\ref{cor:simple}).
\item A new proof, through $F$, of the local rigidity of balls in every dimension (Theorem~\ref{thm:rigidity}), a result due to Agranovsky \cite{Agranovsky} and Kobayashi \cite{Kobayashi}.
\item A bound on the index of a Schiffer eigenvalue (Lemma~\ref{lem:gradient} and Proposition~\ref{prop:index}), with an elementary proof based on Filonov's inequality.
\item Numerical validation and reconstruction of a $D_{10}$-symmetric Schiffer domain (Section~\ref{sec:numres}).
\end{itemize}

\subsection*{Notation} $\Omega\subset\R^N$ is bounded with boundary $\Gamma$ of class $C^3$; $\nu$ is the outward normal; $H$ is the sum of the principal curvatures; $\mu=\frac N2-1$; for a vector field $V$, $V_n=V\cdot\nu$; $\Pi_0$ removes the mean over $\Gamma$; $\langle f\rangle_\Gamma$ denotes the mean of $f$ over $\Gamma$.

\section{A Rellich identity}

\begin{lemma}\label{lem:rellich}
If $\Omega$ satisfies \eqref{eq:schiffer} with $\int_\Omega u^2=1$, then $c^2=\dfrac{2}{N|\Omega|}$.
\end{lemma}

\begin{proof}
The Rellich identity for $\Delta u+\lambda u=0$ reads
\[
\int_\Gamma(x\cdot\nu)\bigl(|\nabla u|^2-\lambda u^2\bigr)\dd\sigma-2\int_\Gamma(x\cdot\nabla u)\,\partial_\nu u\dd\sigma=(N-2)\int_\Omega|\nabla u|^2-N\lambda\int_\Omega u^2 .
\]
Since $\nabla u=0$ on $\Gamma$, the left-hand side equals $-\lambda c^2\int_\Gamma x\cdot\nu=-\lambda c^2N|\Omega|$. Since $\int_\Omega|\nabla u|^2=\lambda$, the right-hand side equals $-2\lambda$.
\end{proof}

For the disc of radius $R$ we recover $c^2=1/(\pi R^2)$, which can be checked directly using $\int_0^RJ_0(kr)^2r\dd r=\frac{R^2}2J_0(kR)^2$ when $J_1(kR)=0$.

\section{Bourget's hypothesis and Siegel's theorem}

\begin{hypothesis}[Bourget, 1866]
For $n\in\mathbb N$ and an integer $m\ge1$, $J_n$ and $J_{n+m}$ have no common positive zero.
\end{hypothesis}

\begin{theorem}[Siegel 1929; Lindemann]\label{thm:siegel}
Let $\nu\in\Q$, $\nu\ge0$, and $\xi\in\Qbar\setminus\{0\}$. Then $J_\nu(\xi)\ne0$. More precisely, if $2\nu\notin2\mathbb Z+1$, the numbers $J_\nu(\xi)$ and $J_\nu'(\xi)$ are algebraically independent.
\end{theorem}

\begin{proof}[Sketch for $2\nu\notin2\mathbb Z+1$]
The function $\Gamma(\nu+1)(z/2)^{-\nu}J_\nu(z)$ is an $E$-function in Siegel's sense, solving a second-order linear differential equation with coefficients in $\Qbar(z)$, which is irreducible when $\nu\notin\frac12+\mathbb Z$. Siegel's method, completed by Shidlovskii, yields the algebraic independence of the values at every non-zero algebraic point; see \cite{Siegel,Shidlovskii}.
\end{proof}

\begin{proof}[Proof for $\nu=n+\frac12$]
We have
\[
J_{n+1/2}(x)=\sqrt{\tfrac{2}{\pi x}}\,\bigl[P_n(1/x)\sin x-Q_n(1/x)\cos x\bigr],\qquad P_n,Q_n\in\Q[t].
\]
Let $x_0\in\Qbar^*$ be a zero, and $a=P_n(1/x_0)$, $b=Q_n(1/x_0)$, which are algebraic. If $a=b=0$, then $J_{n+1/2}$ and $J_{-n-1/2}$ both vanish at $x_0$, contradicting the non-vanishing of their Wronskian. From $a\sin x_0=b\cos x_0$ we get $e^{2ix_0}(a-ib)=a+ib$, with $a\pm ib$ not both zero; hence $e^{2ix_0}\in\Qbar$, contradicting Lindemann's theorem.
\end{proof}

\begin{corollary}[Generalized Bourget]\label{cor:bourget}
Let $\nu\in\Q$, $\nu>0$, and $m\ge1$ an integer. Then $J_\nu$ and $J_{\nu+m}$ have no common positive zero.
\end{corollary}

\begin{proof}
\emph{Step 1.} $J_{\nu-1}$ and $J_\nu$ have no common zero $x_0>0$: since $J_\nu'=J_{\nu-1}-\frac\nu xJ_\nu$, we would get $J_\nu(x_0)=J_\nu'(x_0)=0$, hence $J_\nu\equiv0$ by Cauchy uniqueness.

\emph{Step 2.} By Lommel, $J_{\nu+m}=J_\nu R_{m,\nu}-J_{\nu-1}R_{m-1,\nu+1}$, where
\[
R_{m,\nu}(z)=\sum_{0\le n\le m/2}(-1)^n\frac{(m-n)!}{n!\,(m-2n)!}\,\frac{\Gamma(\nu+m-n)}{\Gamma(\nu+n)}\Bigl(\frac2z\Bigr)^{m-2n}
\]
is a polynomial in $1/z$ with rational coefficients (since $\nu\in\Q$), with leading term $\frac{\Gamma(\nu+m)}{\Gamma(\nu)}(2/z)^m\ne0$.

\emph{Step 3.} At a common zero $x_0$ we get $J_{\nu-1}(x_0)R_{m-1,\nu+1}(x_0)=0$ with $J_{\nu-1}(x_0)\ne0$. If $m=1$, $R_0=1$: contradiction. If $m\ge2$, $x_0$ is a root of a non-zero polynomial with rational coefficients, hence algebraic, and $J_\nu(x_0)=0$ contradicts Theorem~\ref{thm:siegel}.
\end{proof}

For integer $\nu=n$ this is Bourget's hypothesis. We shall use the case $\nu=N/2$.

\begin{corollary}[Simplicity]\label{cor:simple}
Let $k_\star R>0$ be a zero of $J_{N/2}$, so that $\lambda_\star=k_\star^2$ is a radial Neumann eigenvalue of $B_R$. Then $\lambda_\star$ is simple.
\end{corollary}

\begin{proof}
The Neumann eigenfunctions of $B_R$ are of the form $f_m(r)Y_m(\omega)$, where $Y_m$ is a spherical harmonic of degree $m$ and $f_m(r)=r^{-\mu}J_{\mu+m}(kr)$. Set $x=k_\star R$. The condition $f_m'(R)=0$ is equivalent to
\[
xJ_{\mu+m-1}(x)=(2\mu+m)J_{\mu+m}(x).
\]
For $m=1$, together with $J_{\mu+1}(x)=0$ this gives $J_\mu(x)=0$, excluded by Step~1 above. For $m\ge2$, Lommel's formula based at $J_{\mu+1}=0$ gives $J_{\mu+1+n}=-J_\mu R_{n-1,\mu+2}$, and the condition becomes
\[
J_\mu(x)\bigl[xR_{m-3,\mu+2}(x)-(2\mu+m)R_{m-2,\mu+2}(x)\bigr]=0,\qquad R_{-1}:=0.
\]
The bracket is a Laurent polynomial in $x$ with rational coefficients (for $m=3$ the first term is $x$ itself) whose monomial $x^{-(m-2)}$ comes only from the second term, with a non-zero coefficient. Hence $x$ would be algebraic while $J_{\mu+1}(x)=0$, contradicting Theorem~\ref{thm:siegel}.
\end{proof}

\section{Shape derivative of \texorpdfstring{$F$}{F}}

Let $V\in C^3(\R^N;\R^N)$, $T_t=I+tV$ and $\Omega_t=T_t(\Omega)$. Simplicity of $\lambda$ ensures that $t\mapsto(\lambda_t,u_t)$ is $C^\infty$ near $0$ \cite{HenrotPierre}; the sign of $u_t$ is fixed by continuity. We denote by $u'$ the (Eulerian) shape derivative of $u$.

\begin{lemma}\label{lem:uprime}
We have
\[
(-\Delta-\lambda)u'=\lambda'u\ \text{in }\Omega,\qquad \partial_\nu u'=\dv_\Gamma(V_n\nabla_\Gamma u)+\lambda uV_n\ \text{on }\Gamma,
\]
\[
2\int_\Omega uu'+\int_\Gamma u^2V_n=0,\qquad \lambda'=\int_\Gamma\bigl(|\nabla_\Gamma u|^2-\lambda u^2\bigr)V_n\dd\sigma .
\]
\end{lemma}

\begin{proof}
For $\varphi\in C_c^\infty(\R^N)$ we have $\int_{\Omega_t}\nabla u_t\cdot\nabla\varphi-\lambda_tu_t\varphi=0$. Differentiating with Hadamard's formula gives
\[
\int_\Omega\bigl(\nabla u'\cdot\nabla\varphi-\lambda u'\varphi-\lambda'u\varphi\bigr)+\int_\Gamma\bigl(\nabla u\cdot\nabla\varphi-\lambda u\varphi\bigr)V_n=0.
\]
Taking $\varphi$ supported in $\Omega$ yields the interior equation. Integrating by parts and using $\nabla u=\nabla_\Gamma u$ on $\Gamma$,
\[
\int_\Gamma\partial_\nu u'\,\varphi+\int_\Gamma\bigl(\nabla_\Gamma u\cdot\nabla_\Gamma\varphi-\lambda u\varphi\bigr)V_n=0,
\]
which gives the boundary condition. The normalization is differentiated directly. For $\lambda'$ take $\varphi=u$: the first integral equals $\int_\Gamma u'\partial_\nu u=0$.
\end{proof}

\begin{lemma}[{\cite[Prop.~5.4.18]{HenrotPierre}}]\label{lem:hadamard}
If $g_t$ is defined in a neighbourhood of $\Gamma_t$ and has shape derivative $g'$, then
\[
\frac{d}{dt}\Big|_{t=0}\int_{\Gamma_t}g_t\dd\sigma=\int_\Gamma\bigl(g'+(\partial_\nu g+Hg)V_n\bigr)\dd\sigma .
\]
\end{lemma}

\begin{proposition}\label{prop:dF}
Let $p\in H^1(\Omega)$, $p\perp u$ in $L^2(\Omega)$, be the solution of
\begin{equation}\label{eq:adjoint}
(-\Delta-\lambda)p=-2F(\Omega)\,u\ \text{in }\Omega,\qquad \partial_\nu p=2(u-\bar u)\ \text{on }\Gamma.
\end{equation}
Then
\begin{equation}\label{eq:dF}
dF(\Omega;V)=\int_\Gamma\Bigl[H(u-\bar u)^2+\lambda up-\nabla_\Gamma u\cdot\nabla_\Gamma p-F(\Omega)\,u^2\Bigr]V_n\dd\sigma .
\end{equation}
\end{proposition}

\begin{proof}
\emph{Existence of $p$.} The Fredholm alternative requires $\int_\Omega(-2Fu)u+\int_\Gamma2(u-\bar u)u=0$, which holds since $\int_\Gamma(u-\bar u)u=\int_\Gamma(u-\bar u)^2=F$.

\emph{Raw derivative.} Apply Lemma~\ref{lem:hadamard} to $g=(u-\bar u)^2$. Then $\partial_\nu g=2(u-\bar u)\partial_\nu u=0$, and $g'=2(u-\bar u)(u'-\bar u')$ with $\int_\Gamma(u-\bar u)\bar u'=0$ since $\bar u'$ is constant. Hence
\[
dF=2\int_\Gamma(u-\bar u)u'+\int_\Gamma H(u-\bar u)^2V_n .
\]

\emph{Elimination of $u'$.} Green's formula gives
\[
\int_\Omega\bigl[(-\Delta-\lambda)u'\,p-u'(-\Delta-\lambda)p\bigr]=\int_\Gamma\bigl(u'\partial_\nu p-p\,\partial_\nu u'\bigr).
\]
The left-hand side equals $\lambda'\int_\Omega up+2F\int_\Omega uu'=-F\int_\Gamma u^2V_n$. Thus
\[
2\int_\Gamma(u-\bar u)u'=\int_\Gamma u'\partial_\nu p=-F\int_\Gamma u^2V_n+\int_\Gamma p\,\partial_\nu u' .
\]
We conclude by inserting the Neumann condition of $u'$ and integrating by parts on the closed manifold $\Gamma$: $\int_\Gamma p\,\dv_\Gamma(V_n\nabla_\Gamma u)=-\int_\Gamma V_n\nabla_\Gamma p\cdot\nabla_\Gamma u$.
\end{proof}

\begin{remark}\label{rem:tests}
At a Schiffer domain, $F=0$ and $u-\bar u=0$ on $\Gamma$, so $p=0$ by simplicity of $\lambda$ and $dF=0$. Moreover, the homogeneity $F(t\Omega)=t^{-1}F(\Omega)$ provides the test $dF(\Omega;x)=-F(\Omega)$, and invariance under isometries gives $dF=0$ for translations and rotations.
\end{remark}

\begin{remark}[On {\cite[\S5.3]{Seck24}}]
In the computation of the derivative of $J_2$, one sets $u'=-\partial_\nu u\,V\cdot\nu$, which gives $u'=0$ on $\Gamma$ under the Neumann condition. However, $u'$ is determined by the derivative problem (Lemma~\ref{lem:uprime}, cf.\ \cite[Th.~5.3]{Seck24}) and does not vanish on the boundary in general; the reduced derivative $\int_\Gamma(Hu^2+\gamma)V_n$ thus misses the term $2\int_\Gamma uu'$. The adjoint state \eqref{eq:adjoint} handles this term for $F$.
\end{remark}

\section{Hessian at a Schiffer domain and on the ball}

\begin{proposition}\label{prop:hessian}
Let $\Omega^\star$ be a Schiffer domain, $u=c$ on $\Gamma$. Then
\[
d^2F(\Omega^\star;V,V)=2\int_\Gamma\bigl(u'-\langle u'\rangle_\Gamma\bigr)^2\dd\sigma=2\lambda^2c^2\,\bigl\|\Pi_0w|_\Gamma\bigr\|^2_{L^2(\Gamma)},
\]
where $w\perp u$ solves
\[
(-\Delta-\lambda)w=-c\Bigl(\int_\Gamma V_n\Bigr)u\ \text{in }\Omega,\qquad \partial_\nu w=V_n\ \text{on }\Gamma .
\]
\end{proposition}

\begin{proof}
Write $\mathring u_t=(u_t\circ T_t)|_\Gamma$, $\omega_t$ for the surface Jacobian, $m_t=\int_\Gamma\mathring u_t\omega_t/\int_\Gamma\omega_t$ and $f_t=\mathring u_t-m_t$. Then $F(\Omega_t)=\int_\Gamma f_t^2\omega_t$ and $f_0=0$, so $\frac{d^2}{dt^2}F(\Omega_t)|_{t=0}=2\int_\Gamma\dot f_0^2$. A direct computation gives $\dot m_0=\langle\dot u\rangle_\Gamma$, and $\dot u=u'+V\cdot\nabla u=u'$ on $\Gamma$ since $\nabla u=0$ on $\Gamma$. Finally, Lemma~\ref{lem:uprime} with $\nabla_\Gamma u=0$ gives $\partial_\nu u'=\lambda cV_n$ and $\lambda'=-\lambda c^2\int_\Gamma V_n$; by uniqueness, $u'=\lambda c\,w+\beta u$ for some constant $\beta$, and $u$ is constant on $\Gamma$.
\end{proof}

\begin{remark}
Since $dF(\Omega^\star)=0$, the connection term $dF(\Omega^\star)[\nabla_VW]$ vanishes: the Riemannian Hessian associated with the Sobolev metric $G^A$ of \cite{Seck24} coincides at $\Omega^\star$ with the classical Hessian.
\end{remark}

\begin{proposition}\label{prop:hessball}
Let $B_R\subset\R^N$, $J_{N/2}(kR)=0$, $\lambda=k^2$, and $f_m(r)=r^{-\mu}J_{\mu+m}(kr)$. For a spherical harmonic $Y_m$ of degree $m$ and $V_n=Y_m$,
\[
d^2F(B_R;Y_m,Y_m)=2\lambda^2c^2\Bigl(\frac{f_m(R)}{f_m'(R)}\Bigr)^2\|Y_m\|^2_{L^2(\partial B_R)},\qquad c^2=\frac2{N|B_R|},
\]
for $m\ge1$, and $d^2F=0$ for $m=0$. The form is diagonal in $m$. In dimension $2$, for $V_n=\cos m\theta$,
\[
d^2F=\frac{2k^2}R\Bigl(\frac{J_m(kR)}{J_m'(kR)}\Bigr)^2 .
\]
\end{proposition}

\begin{proof}
For $m\ge1$, $\int Y_m=0$ and $w=\frac{f_m(r)}{f_m'(R)}Y_m$ works; it is orthogonal to the radial function $u$ and well defined since $f_m'(R)\ne0$ by Corollary~\ref{cor:simple}. For $m=0$, $w$ is radial and its trace is constant. In dimension $2$, $f_m/f_m'=J_m/(kJ_m')$ and $c^2=1/(\pi R^2)$ by Lemma~\ref{lem:rellich}.
\end{proof}

\begin{corollary}\label{cor:kernel}
On the ball, the kernel of $d^2F$ is spanned by the modes $m=0$ (dilations) and $m=1$ (translations, since $f_1(R)\propto J_{N/2}(kR)=0$). For every $m\ge2$, $d^2F(Y_m,Y_m)>0$, in every dimension $N\ge2$. Moreover $f_m(R)/f_m'(R)\sim R/m$ as $m\to\infty$, so that $d^2F(V,V)\simeq\|V_n\|^2_{H^{-1}(\Gamma)}$ on the orthogonal complement of the modes $0$ and $1$.
\end{corollary}

\begin{proof}
$J_{\mu+m}(kR)\ne0$ for $m\ge2$ by Corollary~\ref{cor:bourget} applied with $\nu=\mu+1=N/2$ and gap $m-1\ge1$. The asymptotics follow from $J_\nu(x)\sim(x/2)^\nu/\Gamma(\nu+1)$ as $\nu\to\infty$ with $x$ fixed.
\end{proof}

Positivity only holds in an $H^{-1}$ norm, weaker than the $C^{2,\beta}$ norm in which the Taylor remainder is controlled: this is the two-norm discrepancy pointed out by Dambrine and Pierre \cite{DambrinePierre}. The next section circumvents this obstacle.

\section{Local rigidity of balls: a proof through \texorpdfstring{$F$}{F}}\label{sec:rigidity}

The local rigidity of balls among Schiffer domains is known: it was proved by Agranovsky \cite{Agranovsky} in the plane and by Kobayashi \cite{Kobayashi} in every dimension, and stability results in the same direction were obtained by Canuto \cite{Canuto} through a perturbation method. In this section we give a new proof of this result, based on the functional $F$ and its Hessian; Remark~\ref{rem:new} explains what this proof adds.

\subsection{Why Crandall--Rabinowitz does not apply directly} At a Schiffer domain, $\nabla u=0$ on $\Gamma$, and every natural formulation is degenerate. If one imposes $u=1$ and measures $\partial_\nu u$, the linearization has order $0$ and, moreover, $\lambda_\star$ is a Dirichlet eigenvalue of the ball (eigenfunctions $\partial_iu$). If one imposes the Neumann condition and measures the trace, the linearization has order $-1$. There is therefore no Fredholm framework. For uniqueness, interpolation suffices.

\subsection{Setting} For small $\rho\in C^{2,\beta}(\Sph)$, set $\Omega_\rho=\{r\omega:0\le r<R(1+\rho(\omega))\}$. Let $\lambda(\rho)$ be the unique Neumann eigenvalue of $\Omega_\rho$ close to $\lambda_\star$ (simple by Corollary~\ref{cor:simple}), $u_\rho$ the normalized eigenfunction, and
\[
\Phi(\rho)=\Pi_0\bigl[u_\rho\bigl(R(1+\rho(\omega))\omega\bigr)\bigr]\in C^{2,\beta}(\Sph),
\]
where $\Pi_0$ removes the mean over the sphere. Then $\Phi(\rho)=0$ if and only if $\Omega_\rho$ is a Schiffer domain for $\lambda(\rho)$. We denote by $P_m$ the projection onto spherical harmonics of degree $m$.

\begin{theorem}[Local rigidity of balls; Agranovsky \cite{Agranovsky}, Kobayashi \cite{Kobayashi}]\label{thm:rigidity}
Let $\lambda_\star=k_\star^2$ with $J_{N/2}(k_\star R)=0$. There exists $\varepsilon>0$ such that: if $\Omega$ is a Schiffer domain for an eigenvalue $\lambda$ with $|\lambda-\lambda_\star|<\varepsilon$ and if, after translation and dilation, $\partial\Omega=\partial\Omega_\rho$ with $\|\rho\|_{C^{4,\beta}}<\varepsilon$, then $\Omega$ is a ball.
\end{theorem}

\begin{proof}[New proof]
\emph{Step 1 (regularity).} Transport the problem to $B_R$ via $\Psi_\rho(x)=x\bigl(1+\chi(|x|)\rho(x/|x|)\bigr)$, where $\chi$ is a cut-off equal to $1$ near $|x|=R$. The transported problem is in divergence form with $C^{1,\beta}$ coefficients, so $\hat u=u_\rho\circ\Psi_\rho\in C^{2,\beta}(\overline{B_R})$. The implicit function theorem applied to the pair $(\hat u,\lambda)$ (simple eigenvalue) shows that $\Phi:U\subset C^{2,\beta}\to C^{2,\beta}$ is analytic. Thus $\Phi(\rho)=L\rho+Q(\rho)$ with $\|Q(\rho)\|_{C^{2,\beta}}\le C\|\rho\|^2_{C^{2,\beta}}$.

\emph{Step 2 (linearization).} To first order, the deformation has normal velocity $V_n=R\rho$, and the material derivative of the trace is $u'$. By Propositions~\ref{prop:hessian} and~\ref{prop:hessball}, $LY_m=\ell_mY_m$ with $\ell_0=\ell_1=0$ and $\ell_m=\lambda_\star cR\,f_m(R)/f_m'(R)$ for $m\ge2$, with $c_1/m\le|\ell_m|\le c_2/m$ (Lemma~\ref{lem:multiplier}).

\emph{Step 3 (normalization).} A dilation allows us to impose $P_0\rho=0$. A translation $a\in\R^N$ changes $P_1\rho$ through a map whose differential at $a=0$ is $\approx I/R$; the implicit function theorem allows us to impose $P_1\rho=0$. These operations preserve $C^{4,\beta}$ smallness (after shrinking $\varepsilon$).

\emph{Step 4 (inverse estimate).} On $\{P_0\rho=P_1\rho=0\}$ we have
\begin{equation}\label{eq:inverse}
\|\rho\|_{C^{1,\beta}}\le C\|L\rho\|_{C^{2,\beta}} .
\end{equation}
This is Proposition~\ref{prop:inverse}, proved in \S\ref{sec:inverse}.

\emph{Step 5 (interpolation).} If $\Phi(\rho)=0$, then $L\rho=-Q(\rho)$, whence $\|\rho\|_{C^{1,\beta}}\le C\|\rho\|^2_{C^{2,\beta}}$. The H\"older interpolation inequality
\[
\|\rho\|_{C^{2,\beta}}\le C\|\rho\|^{2/3}_{C^{1,\beta}}\|\rho\|^{1/3}_{C^{4,\beta}}
\]
gives $\|\rho\|_{C^{1,\beta}}\le C\|\rho\|^{4/3}_{C^{1,\beta}}\|\rho\|^{2/3}_{C^{4,\beta}}$. If $\rho\ne0$, then $1\le C\|\rho\|^{1/3}_{C^{1,\beta}}\|\rho\|^{2/3}_{C^{4,\beta}}\le C\|\rho\|_{C^{4,\beta}}$, which is impossible for $\varepsilon<1/C$. Hence $\rho=0$.
\end{proof}

\begin{remark}[What the new proof adds]\label{rem:new}
Theorem~\ref{thm:rigidity} is not new; each of the works cited above uses its own smallness assumptions on the domain. The proof given here is new, and has the following features. It is a single argument for every dimension $N\ge2$, carried out through the functional $F$. The non-degeneracy comes from the explicit Hessian on the ball (Proposition~\ref{prop:hessball}) and from the arithmetic Corollaries~\ref{cor:bourget} and~\ref{cor:simple}, which hold for every rational order and thus cover odd and even dimensions alike. The loss of one derivative is identified exactly, through the two-sided bound $|\ell_m|\asymp1/m$ (Lemma~\ref{lem:multiplier}), and shown to be sharp (Remark~\ref{rem:debye}); it is the two-norm discrepancy of Dambrine and Pierre \cite{DambrinePierre}, and it is overcome by interpolation rather than by a Nash--Moser scheme. Estimate \eqref{eq:inverse} is proved in \S\ref{sec:inverse} by a PDE argument (Schauder estimates for the Helmholtz Dirichlet problem off its kernel).
\end{remark}

\begin{remark}
By Williams \cite{Williams81}, a Lipschitz domain without the Pompeiu property has analytic boundary, which justifies the use of analytic classes for existence questions. Corollary~\ref{cor:kernel} shows that the kernel of $L$ reduces to symmetries: there is no Crandall--Rabinowitz bifurcation from balls, and the counterexamples \cite{ColbrookStepaniants,CaoLaboraDeDiosPont,Guo} lie outside the neighbourhood given by Theorem~\ref{thm:rigidity}, whose size depends on $\lambda_\star$ and is not quantified. They need not be far from balls in amplitude: the $D_{10}$ domain of Remark~\ref{rem:d10} is within $3.7\,\%$ of the disc, but far from it in the $C^{4,\beta}$ norm. In the plane, the counterexample of \cite{ColbrookStepaniants} is reached from another family, that of the non-radial solutions of the constant-flux problem constructed by Wheeler \cite{Wheeler}.
\end{remark}

\subsection{Proof of the inverse estimate}\label{sec:inverse} Throughout this subsection, $x=k_\star R$, $\nu_m=\mu+m$, and $f_m(r)=r^{-\mu}J_{\nu_m}(k_\star r)$. We denote by $h_{m,j}$ the coefficients of a function $h$ on $\Sph$ in an orthonormal basis $(Y_{m,j})_j$ of spherical harmonics of degree $m$. H\"older norms on $\partial B_R$ and on $\Sph$ are identified through the dilation $\omega\mapsto R\omega$, at the cost of constants depending only on $R$.

\begin{lemma}[Two-sided bound on the multiplier]\label{lem:multiplier}
For $m\ge2$ we have $f_m(R)\ne0$, $f_m'(R)\ne0$, and
\[
\ell_m=\frac{\lambda_\star cR^2}{m-\theta_m},\qquad \theta_m=x\,\frac{J_{\nu_m+1}(x)}{J_{\nu_m}(x)} .
\]
If moreover $m\ge\sqrt2\,x$, then
\[
0<\theta_m\le\frac{x^2}{\nu_m+1}\le\frac m2,\qquad \theta_m=\frac{x^2}{2(\nu_m+1)}+O(m^{-3}).
\]
In particular there exist $0<c_1\le c_2$ such that $c_1/m\le|\ell_m|\le c_2/m$ for all $m\ge2$.
\end{lemma}

\begin{proof}
$f_m(R)\ne0$ by Corollary~\ref{cor:bourget} (gap $m-1\ge1$ with $J_{\mu+1}=J_{N/2}$), and $f_m'(R)\ne0$ by Corollary~\ref{cor:simple}. The relation $J_\nu'=\frac\nu xJ_\nu-J_{\nu+1}$ gives
\[
\frac{f_m'(R)}{f_m(R)}=k_\star\frac{J'_{\nu_m}(x)}{J_{\nu_m}(x)}-\frac\mu R=\frac1R\Bigl(\nu_m-\mu-x\frac{J_{\nu_m+1}(x)}{J_{\nu_m}(x)}\Bigr)=\frac{m-\theta_m}R,
\]
whence the expression of $\ell_m=\lambda_\star cR\,f_m(R)/f_m'(R)$.

Assume $m\ge\sqrt2\,x$, so that $\nu_m\ge m\ge x$. Set $s_n=x\,J_{\nu_m+n+1}(x)/J_{\nu_m+n}(x)$ for $n\ge0$, so that $s_0=\theta_m$. The recurrence $J_{\nu-1}+J_{\nu+1}=\frac{2\nu}xJ_\nu$ reads
\[
s_n=\frac{x^2}{2(\nu_m+n+1)-s_{n+1}},
\]
and $s_0$ is the limit of the corresponding Gauss continued fraction, whose convergents are obtained by starting from the tail $0$ \cite[\S5.6]{Watson}. If $0\le s_{n+1}\le\nu_m+n+1$, then
\[
\frac{x^2}{2(\nu_m+n+1)}\le s_n\le\frac{x^2}{\nu_m+n+1}\le\nu_m+n,
\]
the last inequality following from $x^2\le\nu_m^2\le(\nu_m+n)(\nu_m+n+1)$. The interval is therefore stable along the convergents, and the limit satisfies $0<\theta_m\le x^2/(\nu_m+1)$. Since $m(m+1)\ge2x^2$, we have $x^2/(\nu_m+1)\le x^2/(m+1)\le m/2$. Finally $\theta_m=x^2/(2(\nu_m+1)-s_1)$ with $0\le s_1\le x^2/(\nu_m+2)$, which gives the expansion.

For $m\ge\sqrt2\,x$ we get $\frac m2\le m-\theta_m\le m$, hence $\lambda_\star cR^2/m\le|\ell_m|\le2\lambda_\star cR^2/m$. The indices $2\le m<\sqrt2\,x$ are finitely many and $\ell_m\ne0$ for each of them, which concludes.
\end{proof}

\begin{lemma}[Helmholtz Dirichlet problem off the kernel]\label{lem:dirichlet}
Let $\mathcal K=\{f_1(r)Y_1(\omega):Y_1\text{ a spherical harmonic of degree }1\}$. Then $\mathcal K$ is exactly the Dirichlet eigenspace of $B_R$ associated with $\lambda_\star$. Moreover, for every $h\in C^{2,\beta}(\partial B_R)$ with $P_0h=P_1h=0$, there is a unique $w\in C^{2,\beta}(\overline{B_R})$ such that
\[
\Delta w+\lambda_\star w=0\ \text{in }B_R,\qquad w=h\ \text{on }\partial B_R,\qquad w\perp\mathcal K\ \text{in }L^2(B_R),
\]
and it satisfies $\|w\|_{C^{2,\beta}(\overline{B_R})}\le C\|h\|_{C^{2,\beta}(\partial B_R)}$, with $C=C(N,R,k_\star,\beta)$. Its coefficients are $w_{m,j}(r)=h_{m,j}f_m(r)/f_m(R)$ for $m\ge2$, and $w_0=w_{1,j}=0$.
\end{lemma}

\begin{proof}
\emph{Kernel.} A Dirichlet eigenfunction of $B_R$ with eigenvalue $k_\star^2$ decomposes into modes $f_m(r)Y_m$ with $f_m(R)=0$, that is $J_{\mu+m}(x)=0$. This holds for $m=1$; it fails for $m=0$ (since $J_\mu$ and $J_{\mu+1}$ have no common zero, Step~1 of Corollary~\ref{cor:bourget}) and for $m\ge2$ (Corollary~\ref{cor:bourget}).

\emph{Existence.} Let $H$ be the harmonic extension of $h$; by Schauder, $\|H\|_{C^{2,\beta}}\le C\|h\|_{C^{2,\beta}}$. We look for $w=H+v$ with $v\in H^1_0(B_R)$ and $(\Delta+\lambda_\star)v=-\lambda_\star H$. By the Fredholm alternative this is solvable if and only if $\int_{B_R}H\varphi=0$ for all $\varphi\in\mathcal K$. For $\varphi\in\mathcal K$, Green's formula gives
\[
\lambda_\star\int_{B_R}H\varphi=\int_{B_R}\bigl[(\Delta+\lambda_\star)H\bigr]\varphi=\int_{\partial B_R}\bigl(\partial_\nu H\,\varphi-h\,\partial_\nu\varphi\bigr)=-f_1'(R)\int_{\partial B_R}hY_1=0,
\]
since $\varphi=0$ on $\partial B_R$ and $P_1h=0$. We choose the solution $v\perp\mathcal K$, which determines $w$ uniquely. Boundary Schauder regularity gives $w\in C^{2,\beta}(\overline{B_R})$ \cite[Th.~6.14, 6.19]{GilbargTrudinger}.

\emph{Estimate.} The global Schauder estimate \cite[Th.~6.6]{GilbargTrudinger} gives $\|w\|_{C^{2,\beta}}\le C(\|w\|_{C^0}+\|h\|_{C^{2,\beta}})$. It therefore suffices to show $\|w\|_{C^0}\le C\|h\|_{C^{2,\beta}}$. Otherwise there are $h_n\to0$ in $C^{2,\beta}$ with $\|w_n\|_{C^0}=1$. The sequence $(w_n)$ is bounded in $C^{2,\beta}$; by Arzel\`a--Ascoli a subsequence converges in $C^2(\overline{B_R})$ to some $w$ with $(\Delta+\lambda_\star)w=0$, $w=0$ on the boundary and $w\perp\mathcal K$. Hence $w\in\mathcal K\cap\mathcal K^\perp=\{0\}$, contradicting $\|w\|_{C^0}=1$.

\emph{Coefficients.} For each $(m,j)$, the function $w_{m,j}(r)=\int_{\Sph}w(r\omega)Y_{m,j}(\omega)\dd\omega$ solves the radial Bessel equation
\[
r^{1-N}\bigl(r^{N-1}w_{m,j}'\bigr)'+\Bigl(\lambda_\star-\frac{m(m+N-2)}{r^2}\Bigr)w_{m,j}=0
\]
and is bounded at $r=0$; it is therefore a multiple of $f_m$. The boundary condition $w_{m,j}(R)=h_{m,j}$ fixes the multiple when $f_m(R)\ne0$, that is for $m\ne1$; for $m=0$, $h_0=0$ gives $w_0=0$. For $m=1$, $w_{1,j}$ is a multiple of $f_1$, which vanishes by the condition $w\perp\mathcal K$.
\end{proof}

\begin{proposition}[Inverse estimate]\label{prop:inverse}
There exists $C=C(N,R,k_\star,\beta)$ such that, for every $\rho\in C^{2,\beta}(\Sph)$ with $P_0\rho=P_1\rho=0$,
\[
\|\rho\|_{C^{1,\beta}(\Sph)}\le C\,\|L\rho\|_{C^{2,\beta}(\Sph)} .
\]
\end{proposition}

\begin{proof}
Set $h(R\omega)=L\rho(\omega)/(\lambda_\star cR)$. Since $L$ is diagonal in spherical harmonics and $\ell_0=\ell_1=0$, we have $h\in C^{2,\beta}(\partial B_R)$, $P_0h=P_1h=0$ and
\[
h_{m,j}=\frac{\ell_m}{\lambda_\star cR}\,\rho_{m,j}=\frac{f_m(R)}{f_m'(R)}\,\rho_{m,j}\qquad(m\ge2).
\]
Let $w$ be the solution given by Lemma~\ref{lem:dirichlet}. Its coefficients are $w_{m,j}(r)=\rho_{m,j}f_m(r)/f_m'(R)$ for $m\ge2$, and $0$ for $m\le1$. Hence $\partial_rw_{m,j}(R)=\rho_{m,j}$ for all $(m,j)$. Since $w\in C^{2,\beta}(\overline{B_R})$, the function $\omega\mapsto\partial_rw(R\omega)$ lies in $C^{1,\beta}(\Sph)$, and differentiation under the integral is legitimate; it has the same coefficients as $\rho$, hence equals $\rho$. Therefore
\[
\|\rho\|_{C^{1,\beta}}\le C\|\nabla w\|_{C^{1,\beta}(\overline{B_R})}\le C\|w\|_{C^{2,\beta}(\overline{B_R})}\le C\|h\|_{C^{2,\beta}(\partial B_R)}\le C\|L\rho\|_{C^{2,\beta}}. \qedhere
\]
\end{proof}

\begin{remark}[Relation with Debye's asymptotics]\label{rem:debye}
Lemma~\ref{lem:multiplier} is the large-order, fixed-argument form of Debye's expansions: for $m\ge\sqrt2\,x$ it gives
\[
\frac1{\ell_m}=\frac1{\lambda_\star cR^2}\Bigl(m-\frac{x^2}{2(m+\mu+1)}+O(m^{-3})\Bigr).
\]
On the modes $m\ge2$ we thus have $L^{-1}=(\lambda_\star cR^2)^{-1}\bigl(D-\frac{x^2}2(D+\mu+1)^{-1}+K\bigr)$, where $DY_m=mY_m$, i.e.\ $D=(-\Delta_{\Sph}+\mu^2)^{1/2}-\mu$, and $K$ is a multiplier with symbol $O(m^{-3})$. This is a classical pseudo-differential operator of order $1$ with principal symbol $|\xi|/(\lambda_\star cR^2)$, which recovers Proposition~\ref{prop:inverse} through the symbolic calculus \cite{Strichartz}. The Dirichlet-problem proof above avoids this calculus.

The estimate is sharp: for $\rho=Y_m$, Lemma~\ref{lem:multiplier} shows that $\|L\rho\|$ decays exactly like $m^{-1}\|\rho\|$, so the loss of one derivative cannot be avoided.
\end{remark}

\section{Index constraint}\label{sec:indexconstraint}

Throughout this section, $\lambda_1^{\mathcal N}=0\le\lambda_2^{\mathcal N}\le\cdots$ and $\lambda_1^{\mathcal D}<\lambda_2^{\mathcal D}\le\cdots$ denote the Neumann and Dirichlet eigenvalues of $\Omega$, counted with multiplicity.

\begin{lemma}\label{lem:gradient}
Let $\Omega$ be a Schiffer domain for $\lambda>0$. The functions $\partial_iu$, $1\le i\le N$, are linearly independent Dirichlet eigenfunctions of $\Omega$ for $\lambda$. In particular $\lambda$ is a Dirichlet eigenvalue of multiplicity at least $N$.
\end{lemma}

\begin{proof}
Since $\nabla u=0$ on $\Gamma$, each $\partial_iu\in H^1_0(\Omega)$ satisfies $\Delta\partial_iu+\lambda\partial_iu=0$. If $a\cdot\nabla u\equiv0$ with $a\ne0$, then $u$ is constant on each chord parallel to $a$ and equals $c$ at its endpoints, so $u\equiv c$, which contradicts $\lambda>0$.
\end{proof}

For the disc, the first non-zero radial Neumann eigenvalue is $\lambda_6$ (since $j_{1,1}'<j_{2,1}'<j_{0,1}'$ with multiplicities $2,2,1$), and the next one is $\lambda_{17}$. In dimension $2$, with the convention $\lambda_1^{\mathcal N}=0$, Deng \cite{Deng} proved that a Schiffer domain with connected boundary and $\lambda<\lambda_8^{\mathcal N}(\Omega)$ is a disc, extending an earlier result of Aviles \cite{Aviles} for convex domains.

\begin{proposition}\label{prop:index}
Let $\Omega\subset\R^N$ be a bounded connected domain which is a Schiffer domain for $\lambda=\lambda_j^{\mathcal N}(\Omega)$.
\begin{enumerate}[label=(\roman*)]
\item Then $j\ge N+3$.
\item If $N=2$, $\partial\Omega$ is connected and $\Omega$ is not a disc, then $\lambda$ is a Dirichlet eigenvalue of multiplicity at least $3$ and $j\ge6$.
\end{enumerate}
\end{proposition}

\begin{proof}
(i) By Lemma~\ref{lem:gradient}, $\lambda$ is a Dirichlet eigenvalue of multiplicity at least $N\ge2$. Since $\lambda_1^{\mathcal D}$ is simple ($\Omega$ connected), $\lambda=\lambda_m^{\mathcal D}=\dots=\lambda_{m+N-1}^{\mathcal D}$ with $m\ge2$. Filonov's inequality \cite{Filonov} gives $\lambda^{\mathcal N}_{m+N}<\lambda^{\mathcal D}_{m+N-1}=\lambda$: at least $m+N\ge N+2$ Neumann eigenvalues (counted with multiplicity, including $\lambda_1^{\mathcal N}=0$) lie strictly below $\lambda$, hence $j\ge N+3$.

(ii) For every Killing field $X(x)=b+\omega x^\perp$ of the plane, the function $w_X=X\cdot\nabla u$ satisfies $(\Delta+\lambda)w_X=0$ (the Laplacian commutes with rigid motions) and $w_X=0$ on $\Gamma$ (since $\nabla u=0$ on $\Gamma$). The linear map $X\mapsto w_X$ is injective on this $3$-dimensional space. Indeed, if $w_X\equiv0$ with $\omega=0$, we conclude as in Lemma~\ref{lem:gradient}. If $\omega\ne0$, $X$ generates the rotations about some point $a$ and $u$ is radial with respect to $a$. Then $\Gamma\subset\{u=c\}$ lies in a union of circles centred at $a$, and since $\Gamma$ is connected, $\Omega$ is a disc. Hence the Dirichlet multiplicity of $\lambda$ is at least $3$; we have $\lambda=\lambda^{\mathcal D}_{m+2}$ with $m\ge2$, and Filonov gives $\lambda^{\mathcal N}_{m+3}<\lambda$, whence $j\ge m+4\ge6$.
\end{proof}

\begin{remark}\label{rem:discindex}
Assertion (ii) does not apply to discs, since its proof uses that $\Omega$ is not a disc: for a disc, $w_X\equiv0$ for the rotations about its centre, the Dirichlet multiplicity of $\lambda=j_{1,1}^2/R^2$ is $2$, and (i) only gives $j\ge5$; the first radial Schiffer eigenvalue of the disc is in fact $\lambda^{\mathcal N}_6$. Nor is (ii) sharp: by Deng's theorem \cite{Deng}, a non-circular Schiffer domain with connected boundary satisfies $j\ge8$. The interest of (ii) is that it follows from Filonov's inequality alone.
\end{remark}

\begin{remark}
The argument of (ii) extends to $\R^N$. Let $\mathfrak e(N)$ be the Lie algebra of Killing fields of $\R^N$, of dimension $N(N+1)/2$, and $\mathfrak k=\{X\in\mathfrak e(N):X\cdot\nabla u\equiv0\}$. The map $X\mapsto X\cdot\nabla u$ sends $\mathfrak e(N)$ into the Dirichlet eigenspace of $\lambda$, so the Dirichlet multiplicity of $\lambda$ is at least $N(N+1)/2-\dim\mathfrak k$. By Lemma~\ref{lem:gradient}, $\mathfrak k$ contains no non-zero translation, hence $\dim\mathfrak k\le N(N-1)/2$, which recovers the bound $N$.
\end{remark}

\medskip
\noindent\textbf{Question.} For $j\ge2$, let $F_j$ denote the functional \eqref{eq:F} built on $\lambda_j^{\mathcal N}$, defined where this eigenvalue is simple, let $Z_j=\{\Omega:F_j(\Omega)=0,\ |\Omega|=V_0\}$ and $j^\star(N)=\min\{j:Z_j$ contains a domain with connected boundary which is not a ball$\}$. What is $j^\star(2)$?

\smallskip
\noindent\textbf{Partial answer.} We have
\[
8\le j^\star(2)\le277,
\]
the lower bound being proved and the upper bound numerical.
\begin{itemize}[leftmargin=*]
\item \emph{Lower bound.} By Proposition~\ref{prop:index}(ii), $Z_j$ contains no non-circular domain with connected boundary for $j\le5$. Deng's theorem \cite{Deng}, stated with the same convention $\lambda_1^{\mathcal N}=0$, gives more: a non-circular Schiffer domain with connected boundary satisfies $\lambda\ge\lambda_8^{\mathcal N}$, hence $j^\star(2)\ge8$.
\item \emph{Upper bound.} The $D_{10}$-symmetric domain of Section~\ref{sec:numres}, which numerically coincides with the counterexample of Colbrook--Stepaniants \cite{ColbrookStepaniants}, is a Schiffer domain for the \emph{simple} eigenvalue $\lambda^{\mathcal N}_{277}$ (Subsection~\ref{sec:index}). This is the same index as that of the tenth radial mode of the disc, $j_{1,10}^2=\lambda^{\mathcal N}_{277}(B_1)$. The bound $j^\star(2)\le277$ becomes rigorous by combining the certificate of \cite{ColbrookStepaniants} with a certified eigenvalue count.
\end{itemize}
The gap between $8$ and $277$ remains open. Our numerical searches near the first radial modes ($D_2$, $D_3$, $D_4$, $D_{11}$ symmetries) all return to the disc.

\section{Numerical strategy}

\begin{enumerate}[label=(\arabic*)]
\item \emph{Parametrization}: Fourier series for $\rho$ or a conformal map, with dihedral symmetry $D_n$ ($n\ge2$) to remove the mode $m=1$.
\item \emph{Solver}: method of particular solutions (Fourier--Bessel) for analytic boundaries, or $P_2$ finite elements; tracking of $\lambda_j$ by eigenfunction overlap.
\item \emph{Least squares}: since $F=\|r\|^2$ with $r=\Phi(\rho)$, use Levenberg--Marquardt,
\[
(J^\top J+\mu\,\mathcal G)\,\delta=-J^\top r,\qquad \mathcal G=I-A\,\partial_s^2,
\]
where $J$ is obtained from Lemma~\ref{lem:uprime} or from the adjoint \eqref{eq:adjoint}. As $J$ has order $-1$, Sobolev regularization (the role of the metric $G^A$ of \cite{Seck24}) is essential.
\item \emph{Normalization}: minimize $F/\int_\Gamma u^2$ (scale invariant) or impose $|\Omega|=V_0$.
\item \emph{Tests}: $dF(\Omega;x)=-F(\Omega)$; $dF=0$ for translations and rotations; for $\rho=\varepsilon\cos m\theta$ around the disc, $F\approx\pi R^3k^2c^2\varepsilon^2\bigl(J_m(kR)/J_m'(kR)\bigr)^2$.
\item \emph{Certification}: interval arithmetic and a fixed-point argument, as in \cite{ColbrookStepaniants}.
\end{enumerate}

\section{Numerical results}\label{sec:numres}

We implement the strategy of the previous section for planar star-shaped domains $\Omega=\{r\omega:0\le r<R(\theta)\}$, with $R(\theta)=1+\sum_na_n\cos n\theta+\sum_nb_n\sin n\theta$. The solver is the method of particular solutions (Fourier--Bessel basis, subspace criterion of Betcke--Trefethen \cite{BetckeTrefethen}); the adjoint state is computed as $p=-\frac F\lambda\,x\cdot\nabla u+p_h$, with $(\Delta+\lambda)p_h=0$, since $(\Delta+\lambda)(x\cdot\nabla u)=-2\lambda u$. Code and data are available from the author on request (see \emph{Code availability} at the end of the paper).

\subsection{Validation}
\begin{figure}[ht]
\centering
\includegraphics[width=0.92\textwidth]{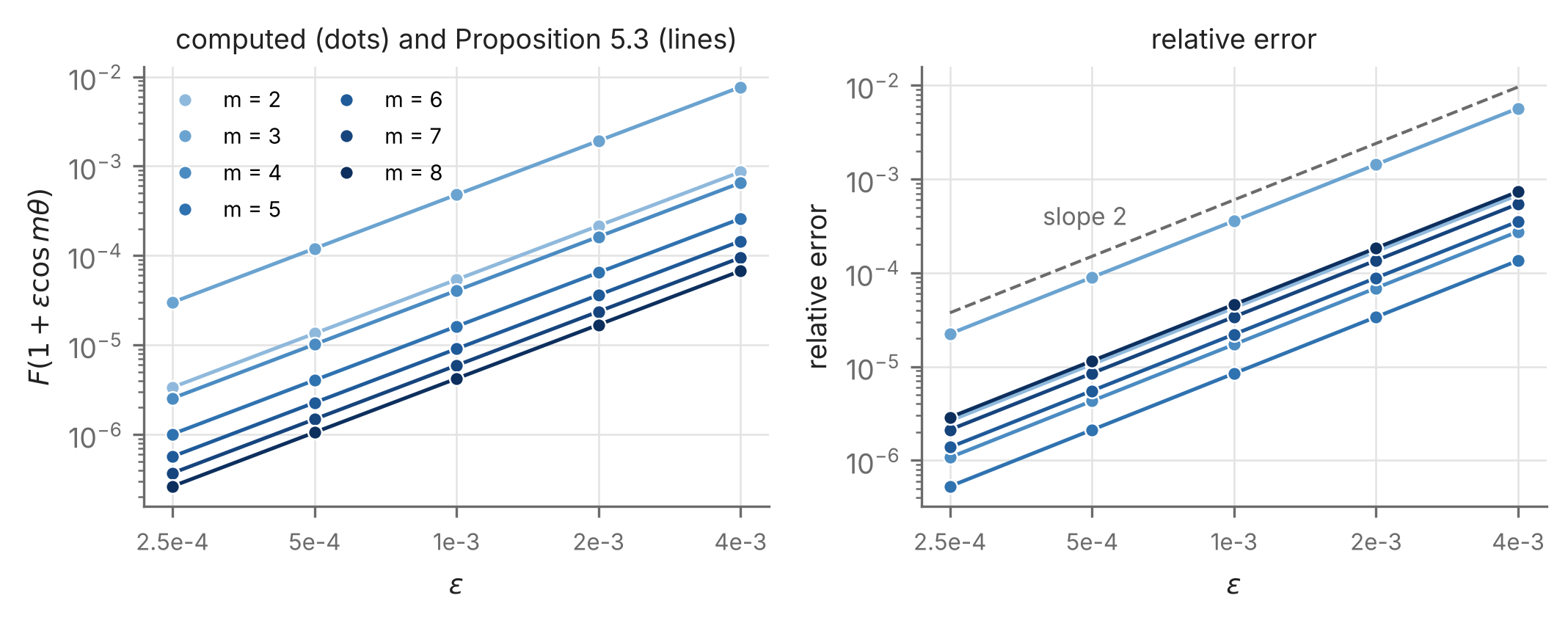}
\caption{Hessian on the disc: computed $F(1+\varepsilon\cos m\theta)$ (dots) and the prediction of Proposition~\ref{prop:hessball} (lines); right, the relative error.}
\label{fig:hessian}
\end{figure}

\begin{itemize}[leftmargin=*]
\item \emph{Lemma~\ref{lem:rellich}.} On the unit disc, $k=j_{1,1}$ up to $10^{-15}$ and $\bar u^2=0.318309886183791$, which is $1/\pi$ to all digits.
\item \emph{Proposition~\ref{prop:dF}.} For $R=1+0.05\cos3\theta+0.03\sin2\theta$, formula \eqref{eq:dF} agrees with centred finite differences up to a relative error between $2\times10^{-9}$ and $2\times10^{-7}$ in six directions; the dilation test $dF(\Omega;x)=-F(\Omega)$ holds up to $10^{-13}$, and $|dF(\Omega;e_i)|<10^{-14}$ for translations.
\item \emph{Proposition~\ref{prop:hessball}.} For $R=1+\varepsilon\cos m\theta$, $m\in\{2,\dots,8\}$, $F$ agrees with the prediction $k^2\varepsilon^2(J_m(k)/J_m'(k))^2$ up to a relative error below $4\times10^{-4}$ for $\varepsilon=10^{-3}$, decreasing like $\varepsilon^2$ (Figure~\ref{fig:hessian}).
\item \emph{Lemma~\ref{lem:multiplier} and Section~\ref{sec:indexconstraint}.} The bounds on $\theta_m$ are verified for $N\in\{2,3\}$ and $2\le m\le40$. The radial Schiffer eigenvalues $j_{1,1}^2$, $j_{1,2}^2$, $j_{1,3}^2$, $j_{1,4}^2$ and $j_{1,10}^2$ of the unit disc are simple, with indices $6$, $17$, $32$, $53$ and $277$; these indices are certified by interval enclosures of the Bessel zeros involved.
\end{itemize}

\subsection{Local rigidity} 
\begin{figure}[ht]
\centering
\includegraphics[width=0.92\textwidth]{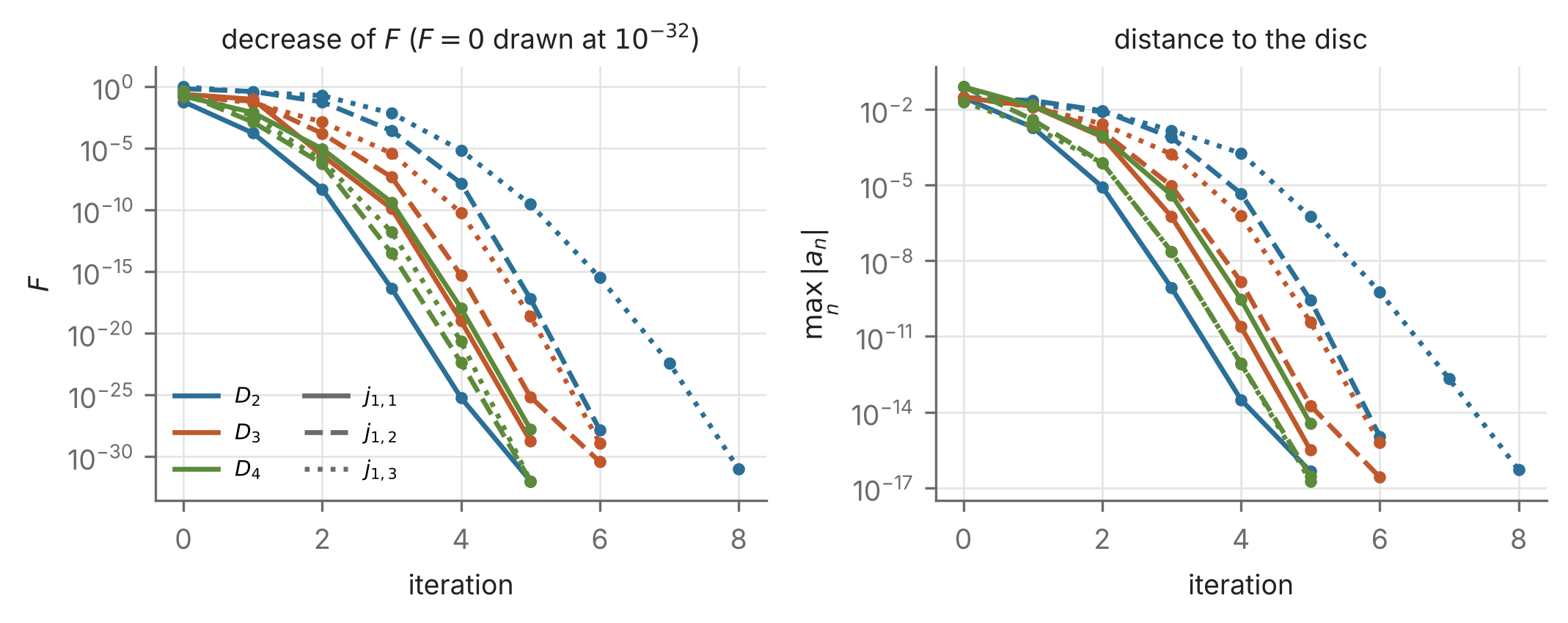}
\caption{Levenberg--Marquardt: decrease of $F$ and of the distance to the disc.}
\label{fig:lm}
\end{figure}

With the symmetries $D_2$, $D_3$ and $D_4$ and the branches issued from $j_{1,1}$, $j_{1,2}$, $j_{1,3}$, the Levenberg--Marquardt method, started 3--8\,\% away from the disc, returns to the disc in 9 to 23 iterations, with $F\approx10^{-28}$ and $\max_n|a_n|\approx10^{-15}$ (Figure~\ref{fig:lm}). Along a direction, fixing $a_3=s$ and minimizing over $a_6,a_9,a_{12}$, we get $F_{\min}(s)/(\frac12d^2F\,s^2)=0.997$ for $s=0.005$: in accordance with Corollary~\ref{cor:kernel}, the other modes do not decrease $F$ at second order.

\subsection{A numerical Schiffer domain with \texorpdfstring{$D_{10}$}{D10} symmetry}\label{sec:d10} 
\begin{figure}[ht]
\centering
\includegraphics[width=0.98\textwidth]{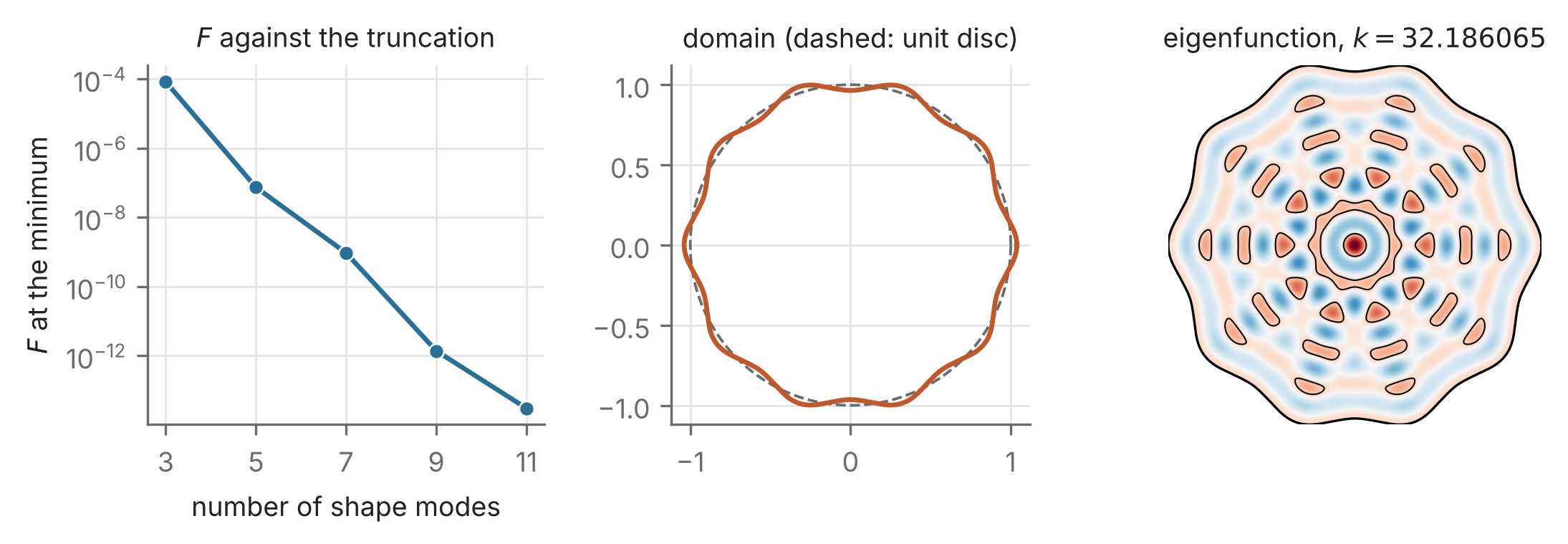}
\caption{$D_{10}$ search: decrease of $F$ with the truncation, domain obtained and eigenfunction (in black, the level line $u=\bar u$).}
\label{fig:d10}
\end{figure}

We look for a non-circular zero of $F$ near the tenth radial mode of the disc ($k=j_{1,10}\approx32.1897$), with $D_{10}$ symmetry, so that $R(\theta)=1+\sum_{j\ge1}a_{10j}\cos10j\theta$. Started from the disc with $a_{10}=0.02$ alone, the Levenberg--Marquardt method returns to the disc: along $a_{10}$, $F$ increases monotonically from the disc, so the non-circular zero is not reached by a naive continuation from the disc. The search is therefore started near that zero, from the coefficients $a_{10},\dots,a_{50}$ displayed below, the others being set to $0$; the minimization is then carried out with $3$, $5$, $7$, $9$ and $11$ shape modes. At fixed truncation the minimizer depends on the starting point, and $F$ decreases with the truncation (Table~\ref{tab:d10}, Figure~\ref{fig:d10}). With eleven shape modes,
\[
\begin{aligned}
R(\theta)={}&1+0.0367605\cos10\theta+0.0013014\cos20\theta+0.0002493\cos30\theta\\
&-0.0003384\cos40\theta+3.79\times10^{-5}\cos50\theta+\dots,
\end{aligned}
\]
with $k=32.186065161$ and $F=3.0\times10^{-14}$.

Two independent checks confirm this result. First, at fixed truncation, $F$ and $k$ do not change when the Fourier--Bessel basis is enlarged ($F=2.98\times10^{-14}$ and $2.91\times10^{-14}$, $k$ unchanged up to $2\times10^{-12}$). Second, Green's formula gives, for $e(x)=e^{-ik\omega\cdot x}$,
\[
\bar u\,k^2\,\widehat{\chi_\Omega}(k\omega)=\int_\Gamma(u-\bar u)\,\partial_\nu e\dd\sigma,\qquad |\widehat{\chi_\Omega}(k\omega)|\le\frac{\sqrt{F(\Omega)\,|\Gamma|}}{\bar u\,k},
\]
and the Fourier transform of the indicator function, computed directly by quadrature, is at most $2.7\times10^{-12}$ on the circle $|\xi|=k$, against about $1.9\times10^{-3}$ on the circles of radius $k\pm0.05$.

\begin{table}[ht]
\centering
\begin{tabular}{@{}cccc@{}}
\toprule
modes & $F$ & $k\,r_c$ & $\max_{|\xi|=k}|\widehat{\chi_\Omega}(\xi)|$\\
\midrule
3 & $8.27\times10^{-5}$ & $32.0584329784$ & $2.8\times10^{-4}$\\
5 & $7.34\times10^{-8}$ & $31.9670053957$ & $1.4\times10^{-6}$\\
7 & $9.26\times10^{-10}$ & $31.9670091510$ & $5.8\times10^{-9}$\\
9 & $1.37\times10^{-12}$ & $31.9670072101$ & $2.5\times10^{-10}$\\
11 & $2.98\times10^{-14}$ & $31.9670072779$ & $2.7\times10^{-12}$\\
\bottomrule
\end{tabular}
\caption{$D_{10}$ search: $r_c$ is the conformal radius of the domain. The interval certified in \cite{ColbrookStepaniants} is $(31.967007261,\,31.967007293)$.}
\label{tab:d10}
\end{table}

Finally, normalized by its conformal radius, the eleven-mode domain has wave number $k\,r_c=31.9670072779$, a value lying in the interval $(31.967007261,\,31.967007293)$ certified by Colbrook and Stepaniants \cite{ColbrookStepaniants} for their $10$-fold symmetric counterexample. With nine modes, $k\,r_c=31.9670072101$ lies $5\times10^{-8}$ below this interval: from seven to nine modes $k\,r_c$ changes by $2\times10^{-6}$, so at nine modes the truncation error is of the order of the width of the interval, and eleven modes are needed. The domain obtained is very likely the counterexample of \cite{ColbrookStepaniants}, recovered here independently as a zero of $F$; our computation is not certified.

\begin{remark}\label{rem:d10}
This domain does not contradict Theorem~\ref{thm:rigidity}: its distance to the disc is $3.7\,\%$ in amplitude, but $\sum_nn^4|a_n|\approx2\times10^3$. At the disc, the Hessian coefficients $k^2(J_m(k)/J_m'(k))^2$ equal $0.51$ for $m=10$, but $5.9\times10^4$ and $4.3\times10^5$ for $m=20$ and $m=30$: the direction $\cos10\theta$ is almost flat, because $j_{10,6}=32.2119$ is very close to $j_{1,10}=32.1897$. This near-coincidence of zeros, forbidden as an equality by Corollary~\ref{cor:bourget}, creates a shallow valley leading to the counterexample. It is not a sufficient criterion: for $(k,m)=(j_{1,6},11)$ the direction is even flatter (coefficient $4.5\times10^{-6}$), yet the $D_{11}$ searches return to the disc.
\end{remark}

\subsection{Index of the Schiffer eigenvalue}\label{sec:index} To count the Neumann eigenvalues of the $D_{10}$ domain we use a second method, independent of the previous one. We set $x=sR(\theta)(\cos\theta,\sin\theta)$, $s\in[0,1]$, and $g=R'/R$. The problem becomes
\[
-\Bigl[(1+g^2)v_{ss}+\frac{1-g'+g^2}{s}v_s-\frac{2g}{s}v_{s\theta}+\frac1{s^2}v_{\theta\theta}\Bigr]=k^2R^2v,\qquad (1+g^2)v_s-g\,v_\theta=0\ \text{at }s=1.
\]
It is discretized by a Fourier--Chebyshev method: $v=\sum_nv_n(s)e^{in\theta}$, with Chebyshev collocation in $s$ and the parity $v_n(-s)=(-1)^nv_n(s)$. The $D_{10}$ symmetry decouples the classes $n\equiv q\pmod{10}$, $q=0,\dots,9$, giving ten generalized problems of moderate size. On the disc the method recovers the exact index $277$ of the radial mode $j_{1,10}$. For the nine-mode $D_{10}$ domain, with three resolutions, ($|n|\le120$, $35$ points), ($|n|\le150$, $40$ points) and ($|n|\le190$, $45$ points):
\begin{itemize}[leftmargin=*]
\item the Schiffer eigenvalue is $k=32.186065158$, in agreement up to $10^{-9}$ with the method of particular solutions ($k=32.1860651576$);
\item it is simple: its nearest neighbours are $32.1088$ (a pair in the classes $q=\pm2$) and $32.1966$ (class $q=5$);
\item exactly $276$ eigenvalues (including $\lambda_1=0$) lie strictly below it, with the same distribution among classes at all three resolutions. Its index is therefore $277$.
\end{itemize}

\subsection*{Code availability} The Python scripts used in Section~\ref{sec:numres} (interval enclosures of Bessel zeros, method of particular solutions with adjoint state, validation tests, $D_{10}$ search, Fourier--Chebyshev eigenvalue count), together with their output and the coefficients of the $D_{10}$ domain, are available from the author on request.

\subsection*{Declarations}
\emph{Funding.} This research received no specific grant from any funding agency.

\noindent\emph{Competing interests.} The author declares that he has no competing interests.

\subsection*{Use of artificial intelligence} The computations, the numerical experiments and part of the writing were carried out with the assistance of a language model (Claude, Anthropic). The author has checked the whole text and takes full responsibility for its content.


\begin{thebibliography}{99}

\bibitem{Agranovsky} M.~L. Agranovsky, On the stability of the spectrum in the Pompeiu problem, \emph{J. Math. Anal. Appl.} \textbf{178} (1993), 269--279.

\bibitem{Aviles} P. Aviles, Symmetry theorems related to Pompeiu's problem, \emph{Amer. J. Math.} \textbf{108} (1986), 1023--1036.

\bibitem{Berenstein80} C.~A. Berenstein, An inverse spectral theorem and its relation to the Pompeiu problem, \emph{J. Analyse Math.} \textbf{37} (1980), 128--144.

\bibitem{BerensteinYang87} C.~A. Berenstein and P. Yang, An inverse Neumann problem, \emph{J. Reine Angew. Math.} \textbf{382} (1987), 1--21.

\bibitem{BetckeTrefethen} T. Betcke and L.~N. Trefethen, Reviving the method of particular solutions, \emph{SIAM Rev.} \textbf{47} (2005), 469--491.

\bibitem{BST} L. Brown, B.~M. Schreiber and B.~A. Taylor, Spectral synthesis and the Pompeiu problem, \emph{Ann. Inst. Fourier (Grenoble)} \textbf{23} (1973), 125--154.

\bibitem{Canuto} B. Canuto, Stability results for the $N$-dimensional Schiffer conjecture via a perturbation method, \emph{Calc. Var. Partial Differential Equations} \textbf{50} (2014), 305--334.

\bibitem{CaoLaboraDeDiosPont} G. Cao-Labora and J. de Dios Pont, Counterexamples to Schiffer's conjecture, arXiv:2608.05114 (2026).

\bibitem{ColbrookStepaniants} M.~J. Colbrook and G. Stepaniants, A computer-assisted counterexample to the planar Pompeiu and Schiffer conjectures, arXiv:2608.01579 (2026).

\bibitem{DambrinePierre} M. Dambrine and M. Pierre, About stability of equilibrium shapes, \emph{M2AN Math. Model. Numer. Anal.} \textbf{34} (2000), 811--834.

\bibitem{Deng} J. Deng, Some results on the Schiffer conjecture in $\R^2$, \emph{J. Differential Equations} \textbf{253} (2012), 2515--2526.

\bibitem{Filonov} N. Filonov, On an inequality between Dirichlet and Neumann eigenvalues for the Laplace operator, \emph{St. Petersburg Math. J.} \textbf{16} (2005), 413--416.

\bibitem{GilbargTrudinger} D. Gilbarg and N.~S. Trudinger, \emph{Elliptic Partial Differential Equations of Second Order}, Springer, reprint of the 1998 edition, 2001.

\bibitem{Guo} J. Guo, Convex counterexamples to the Schiffer and Pompeiu conjectures in dimensions two to eighteen, arXiv:2609.35419, v2 (2026).

\bibitem{HenrotPierre} A. Henrot and M. Pierre, \emph{Shape Variation and Optimization}, EMS Tracts in Mathematics \textbf{28}, EMS, Z\"urich, 2018.

\bibitem{Kobayashi} T. Kobayashi, Perturbation of domains in the Pompeiu problem, \emph{Comm. Anal. Geom.} \textbf{1} (1993), 515--541.

\bibitem{Seck24} D. Seck, On Pompeiu's--Schiffer's conjectures from shape optimization, arXiv:2405.11700 (2024).

\bibitem{Shidlovskii} A.~B. Shidlovskii, \emph{Transcendental Numbers}, de Gruyter, Berlin, 1989.

\bibitem{Siegel} C.~L. Siegel, \"Uber einige Anwendungen diophantischer Approximationen, \emph{Abh. Preuss. Akad. Wiss. Phys.-Math. Kl.} (1929), no.~1.

\bibitem{Strichartz} R.~S. Strichartz, A functional calculus for elliptic pseudo-differential operators, \emph{Amer. J. Math.} \textbf{94} (1972), 711--722.

\bibitem{Watson} G.~N. Watson, \emph{A Treatise on the Theory of Bessel Functions}, 2nd ed., Cambridge University Press, 1944.

\bibitem{Wheeler} M.~H. Wheeler, Non-symmetric solutions to an overdetermined problem for the Helmholtz equation in the plane, arXiv:2509.00455 (2025).

\bibitem{Williams76} S.~A. Williams, A partial solution of the Pompeiu problem, \emph{Math. Ann.} \textbf{223} (1976), 183--190.

\bibitem{Williams81} S.~A. Williams, Analyticity of the boundary for Lipschitz domains without the Pompeiu property, \emph{Indiana Univ. Math. J.} \textbf{30} (1981), 357--369.

\bibitem{WillmsGladwell} N.~B. Willms and G.~M.~L. Gladwell, Saddle points and overdetermined problems for the Helmholtz equation, \emph{Z. Angew. Math. Phys.} \textbf{45} (1994), 1--26.

\bibitem{Yau} S.-T. Yau, Problem section, in \emph{Seminar on Differential Geometry}, Ann. of Math. Stud. \textbf{102}, Princeton University Press, 1982, 669--706.

\end{thebibliography}
\end{document}